\documentclass[11pt,a4paper]{amsart}
\usepackage{amsmath,amssymb,amsthm}
\usepackage{graphicx}
\usepackage{url}
\usepackage[hmargin=23mm,vmargin=22mm]{geometry}

\newtheorem{theorem}{Theorem}[section]

\newtheorem{corollary}[theorem]{Corollary}
\theoremstyle{remark}

\newtheorem{example}[theorem]{Example}

\newcommand{\FP}{\operatorname{FP}}
\newcommand{\dist}{\operatorname{dist}}
\newcommand{\Tr}{\operatorname{Tr}}
\newcommand{\Ent}{\operatorname{Ent}}
\newcommand{\dd}{\,\mathrm{d}}
\newcommand{\R}{\mathbb R}
\newcommand{\D}{\mathbb D}
\newcommand{\A}{\mathcal A}
\newcommand{\T}{\mathcal T}

\title[Regularized Dirichlet traces]{Regularized Dirichlet traces: stability of the ball and boundary corrections}
\author{David Kalaj}
\address{Faculty of Natural Sciences and Mathematics, University of Montenegro\newline
Podgorica, Montenegro}
\email{davidkalaj@gmail.com}

\thanks{\textbf{Funding.} David Kalaj acknowledges support from the Ministry of Education, Science
and Innovation of Montenegro through the grants
\emph{Mathematical Analysis, Optimisation and Machine Learning} and
\emph{Complex-analytic and geometric techniques for non-Euclidean machine
learning: theory and applications}.}
\date{}
\makeatletter
\@ifundefined{subjclassname@2020}{%
  \@namedef{subjclassname@2020}{\textup{2020} Mathematics Subject Classification}}{}
\makeatother

\begin{document}

\begin{abstract}
Dostani\'c evaluated the regularized trace of the inverse Dirichlet
Laplacian on bounded convex planar domains with analytic boundary of
positive curvature in terms of conformal radius. We extend his formula
to every bounded planar open set and prove its analogue for the
critical power \(P_\Omega^{-d/2}\) in every dimension \(d\ge2\).
The ordered trace equals the integrated regular part of the kernel
plus an explicit volume term and may be \(-\infty\). At fixed volume
we bound the trace deficit from the ball in terms of the logarithmic
first-eigenvalue gap and squared Fraenkel asymmetry. Near the disk
we compute the quadratic and cubic terms and the sharp local
coefficient \(1/6\) for the deficit in squared maximal conformal
radius. For \(P_\Omega^{-1}\) on smooth domains in \(d\ge3\), the
spectral and spatial finite parts differ by a boundary term
proportional to surface area in dimension three and to total mean
curvature in dimension four.
\end{abstract}
\maketitle

\section{Introduction}\label{sec:introduction}

In his 2011 paper in \emph{Communications on Pure and Applied
Mathematics}, Dostani\'c \cite{Dostanic} evaluated a regularized sum
of reciprocal Dirichlet eigenvalues using the conformal radius.
Theorem~\ref{thm:critical} extends his identity to arbitrary bounded
open sets at the critical exponent in every dimension \(d\ge2\).
Luttinger's inequality \cite{Luttinger} implies that the ball maximizes
this trace at fixed volume. Our other main result,
Theorem~\ref{thm:stable}, quantifies the loss in terms of the
distance in measure to the nearest ball.

Let \(P_\Omega\) be the positive Dirichlet Laplacian on a nonempty
bounded open set \(\Omega\subset\R^d\), \(d\ge2\), and let
\(\lambda_1(\Omega)\le\lambda_2(\Omega)\le\cdots\) be its eigenvalues,
counted with multiplicity. Write \(p=d/2\), let \(\omega_d\) be the
volume of the unit ball, and set
\begin{equation}\label{eq:constants}
 c_d=\frac{1}{(4\pi)^p\Gamma(p)},\qquad
 A_\Omega=\frac{c_d|\Omega|}{p}
          =\frac{\omega_d|\Omega|}{(2\pi)^d}.
\end{equation}
Weyl's law gives \(\lambda_j(\Omega)^{-p}\sim A_\Omega/j\).
Subtracting the leading term defines the ordered critical trace
\begin{equation}\label{eq:ordered-trace}
 \T_d(\Omega)=\sum_{j=1}^{\infty}
       \left(\lambda_j(\Omega)^{-p}-\frac{A_\Omega}{j}\right).
\end{equation}
Theorem~\ref{thm:critical} shows that the sum exists in
\(\R\cup\{-\infty\}\). For a ball \(B\) of volume \(|\Omega|\), write
\(\A(\Omega)=|\Omega|^{-1}\inf_{x\in\R^d}|\Omega\mathbin{\triangle}(x+B)|\)
for the Fraenkel asymmetry, where \(\triangle\) denotes symmetric
difference. The trace deficit is \(+\infty\) if \(\T_d(\Omega)=-\infty\).

\begin{theorem}[Quantitative stability of the ball]\label{thm:stable}
For each \(d\ge2\) there are constants \(c,C>0\), depending only on
\(d\), such that every nonempty bounded open \(\Omega\subset\R^d\)
satisfies
\begin{equation}\label{eq:stability}
 \T_d(B)-\T_d(\Omega)
 \ge c|\Omega|\log\frac{\lambda_1(\Omega)}{\lambda_1(B)}
 \ge C|\Omega|\,\A(\Omega)^2 .
\end{equation}
Moreover, there is a dimensional constant \(C_d>0\) such that
\begin{equation}\label{eq:large-gap}
 \T_d(B)-\T_d(\Omega)
 \ge c_d|\Omega|\log\frac{\lambda_1(\Omega)}{\lambda_1(B)}
        -C_d|\Omega| .
\end{equation}
The coefficient \(c_d\) in \eqref{eq:large-gap} is sharp as
\(\lambda_1(\Omega)/\lambda_1(B)\to\infty\).
\end{theorem}

The sharp large-gap coefficient can already be seen on a union
\(\Omega_k\) of \(k\) disjoint equal balls of total volume \(|B|\).
For this family the first-eigenvalue ratio is \(k^{2/d}\) and the
trace deficit is exactly \(A_B\log k\).

\subsection{Dostani\'c's formula and its extension}

Let \(\Omega\) be a bounded convex planar domain with analytic
boundary of positive curvature. If \(F:\Omega\to\D\) is a conformal
bijection onto the unit disk, the conformal radius of \(\Omega\) at \(z\) is
\(r_\Omega(z)=(1-|F(z)|^2)/|F'(z)|\). In this notation
Dostani\'c's formula \cite[Theorem~2.1]{Dostanic} reads
\begin{equation}\label{eq:dostanic}
 \sum_{j=1}^{\infty}\left(\frac{1}{\lambda_j(\Omega)}
                          -\frac{|\Omega|}{4\pi j}\right)
 =\frac{1}{2\pi}\int_\Omega\log r_\Omega(z)\dd A(z)
   +\frac{|\Omega|}{4\pi}\left(\gamma+\log\frac{\pi}{|\Omega|}\right),
\end{equation}
where \(dA\) denotes area measure and \(\gamma\) is Euler's constant.
On a simply connected domain the regular part of the Dirichlet Green
function on the diagonal is \((2\pi)^{-1}\log r_\Omega\). This
regular part is also defined on multiply connected and disconnected
planar open sets. In higher dimensions the kernel of \(P_\Omega^{-d/2}\)
has a logarithmic singularity, and its regular part plays the same role.

Let \(k_\Omega(t,x,y)\) be the Dirichlet heat kernel. We use the heat
trace \(Z_\Omega\) and the spectral zeta function \(\zeta_\Omega\)
with the conventions
\begin{align*}
 Z_\Omega(t)&=\Tr(e^{-tP_\Omega})=\sum_{j\ge1}e^{-t\lambda_j}
               =\int_\Omega k_\Omega(t,x,x)\dd x,\qquad t>0,\\
 \zeta_\Omega(s)&=\sum_{j\ge1}\lambda_j^{-s},
                    \qquad \operatorname{Re}s>p .
\end{align*}
Here and below we abbreviate \(\lambda_j(\Omega)\) to \(\lambda_j\)
when \(\Omega\) is fixed. Off the diagonal, the kernel of
\(P_\Omega^{-p}\) is
\[
 K_p(x,y)=\frac1{\Gamma(p)}
       \int_0^\infty t^{p-1}k_\Omega(t,x,y)\dd t .
\]
Its regular part on the diagonal is
\[
 m_p(x)=\lim_{y\to x}\bigl(K_p(x,y)+2c_d\log|x-y|\bigr).
\]
We use Euclidean distance and write \(\log^+u=\max\{\log u,0\}\).
Here \(\Gamma\) is the gamma function and \(\psi=\Gamma'/\Gamma\).

\begin{theorem}[Critical trace formula]\label{thm:critical}
Let \(\Omega\subset\R^d\) be a nonempty bounded open set,
\(d\ge2\), and \(p=d/2\). The limit defining \(m_p(x)\) is finite at
each \(x\in\Omega\), and \(m_p\) is bounded above on \(\Omega\).
The ordered trace \eqref{eq:ordered-trace} exists in
\(\R\cup\{-\infty\}\). In the same extended sense,
\begin{equation}\label{eq:critical}
\begin{aligned}
 \lim_{\eta\downarrow0}
 \left(\zeta_\Omega(p+\eta)-\frac{pA_\Omega}{\eta}\right)
 &=\T_d(\Omega)+A_\Omega(\log A_\Omega+\gamma)\\
 &=\int_\Omega m_p(x)\dd x
   +pA_\Omega\bigl(\gamma-\log 4-\psi(p)\bigr).
\end{aligned}
\end{equation}
The series and the zeta limit are finite if and only if
\(m_p\in L^1(\Omega)\). A sufficient condition is
\(\log^+(1/\dist(\,\cdot\,,\partial\Omega))\in L^1(\Omega)\).
\end{theorem}

The comparison of the ordered sum with the one-sided zeta limit
uses only the leading Weyl law. At equal volumes the heat
representation gives
\begin{equation}\label{eq:heat-deficit}
 \T_d(B)-\T_d(\Omega)=
 \frac1{\Gamma(p)}\int_0^\infty t^{p-1}
                 \bigl(Z_B(t)-Z_\Omega(t)\bigr)\dd t .
\end{equation}
Luttinger's inequality makes the integrand nonnegative. To obtain
\eqref{eq:stability}, we isolate the contribution of the first
eigenvalue using the spectral estimates of Bucur, Lamboley, Nahon
and Prunier \cite{BLNP}.

For a bounded simply connected planar domain,
Corollary~\ref{cor:planar-finite} shows that the trace is finite
exactly when \(\int_\Omega\log^+(1/\dist(x,\partial\Omega))\dd x<\infty\).
Example~\ref{ex:divergent-planar} gives a Jordan domain for which
this integral diverges and the ordered trace is \(-\infty\). For earlier work on planar zeta functions
and regularized sum rules, see \cite{ItzyksonMoussaLuck,Amore}.

\subsection{The deficit near the disk}

Let \(\D\) be the unit disk and let \(\Omega\subset\mathbb C\) be a
bounded simply connected domain of area \(\pi\). For a Riemann map
\(f:\D\to\Omega\), the conformal radius satisfies
\(r_\Omega(f(z))=(1-|z|^2)|f'(z)|\). Choose \(f(0)\) to be a point
where this radius attains its maximum and normalize \(f'(0)>0\).
Then \(r_{\max}:=\max_{w\in\Omega}r_\Omega(w)=f'(0)\) and
\(f''(0)=0\). Write \(d\sigma=dA/\pi\) for normalized area measure
on \(\D\) and \(H_j=\sum_{k=1}^j1/k\) for the harmonic numbers.

\begin{theorem}[Expansion at the disk]\label{thm:hessian}
With this choice of conformal map, write
\[
 f'(z)=\frac{1+g(z)}{\sqrt{1+\mu}},\qquad
 g(z)=\sum_{n\ge2}a_nz^n,\qquad
 \mu=\int_\D |g|^2\dd\sigma=\sum_{n\ge2}\frac{|a_n|^2}{n+1}.
\]
There is a universal \(\eta_0>0\) such that if
\(\eta=\|g\|_\infty\le\eta_0\), then
\begin{equation}\label{eq:radius}
 \T_2(\D)-\T_2(\Omega)
 \ge \left(\frac16-O(\eta)\right)(1-r_{\max}^2).
\end{equation}
The limiting coefficient \(1/6\) is optimal. The quadratic and cubic
terms of the trace deficit are given by
\begin{align}
 \T_2(\D)-\T_2(\Omega)
 &=\frac{1}{2(1+\mu)}
   \sum_{n\ge2}\left(H_{n+1}-\frac32\right)
                    \frac{|a_n|^2}{n+1}
   \notag\\
 &\quad-\frac{\operatorname{Re}\int_\D g^2\overline g\,\dd\sigma}
                    {4(1+\mu)}+O(\eta^2\mu).
 \label{eq:hessian}
\end{align}
For any family with
\(\eta\to0\), \(\mu>0\), the ratio \((\T_2(\D)-\T_2(\Omega))/(1-r_{\max}^2)\) tends to
\(1/6\) if and only if
\begin{equation}\label{eq:pure}
 \sum_{n\ge3}(H_{n+1}-H_3)\frac{|a_n|^2}{n+1}=o(\mu).
\end{equation}
\end{theorem}

The square of the Fraenkel asymmetry in \eqref{eq:stability} also
has the optimal exponent in dimension two, even among domains with
analytic Jordan boundary (Corollary~\ref{cor:planar-exponent}).

\subsection{Boundary corrections for the inverse Laplacian}

In the plane the critical power is the inverse Laplacian itself.
In higher dimensions the regular part of the inverse kernel develops
a nonintegrable singularity at the boundary. Removing a boundary
collar defines a spatial finite part that can be compared with the
spectral finite part at \(z=1\).

Let \(\Omega\subset\R^d\) be a bounded \(C^\infty\) domain,
\(d\ge3\), and denote its Dirichlet Green function by \(G_\Omega\).
The Newtonian regular part is
\[
 m(x)=\lim_{y\to x}
 \left(G_\Omega(x,y)-
       \frac{|x-y|^{2-d}}{(d-2)|\mathbb S^{d-1}|}\right).
\]
Here \(|\mathbb S^{d-1}|\) is the area of the unit sphere. Write
\(r(x)=\dist(x,\partial\Omega)\), let \(\nu\) be the outward unit
normal, and use \(x=y-r\nu(y)\) as coordinates in a boundary collar.
The volume element is \(J_\partial(y,r)\dd r\dd S(y)\). The boundary
heat profiles \(b_j\) are defined by the small-time expansion
\begin{equation}\label{eq:profiles}
 J_\partial(y,r)\bigl[k_\Omega(t,x,x)-(4\pi t)^{-d/2}\bigr]
 \sim\sum_{j\ge0}t^{(j-d)/2}b_j(y,r/\sqrt{t}).
\end{equation}
We write \(\FP_{z=1}\zeta_\Omega(z)\) for the constant term in the
Laurent expansion of the meromorphically continued zeta function at
\(z=1\).

\begin{theorem}[Boundary correction for the inverse]\label{thm:inverse}
For every bounded \(C^\infty\) domain \(\Omega\subset\R^d\), \(d\ge3\),
the spatial finite part exists and
\begin{align}
 \FP_{z=1}\zeta_\Omega(z)
 &=\FP_{\delta\downarrow0}\int_{r(x)>\delta}m(x)\dd x
   \notag\\
 &\quad+\int_{\partial\Omega}\int_0^\infty
             b_{d-3}(y,u)(\gamma-2\log u)\dd u\dd S(y).
 \label{eq:inverse}
\end{align}
The spatial finite part is the constant term after subtracting the
divergent powers and the logarithm of \(\delta\).
\end{theorem}

Only the profile \(b_{d-3}\) enters the correction. In dimension
three the boundary term is \(-(\gamma+\log 2)|\partial\Omega|/(8\pi)\).
In dimension four it is
\((2\gamma/3+1/18)(4\pi)^{-2}\int_{\partial\Omega}H\dd S\), where
\(H\) is the sum of the principal curvatures with respect to the
outward normal, positive on the sphere.

Zeta coefficients and regular parts of kernels have also been studied
on closed manifolds \cite{Ludewig} and in the pseudodifferential
boundary calculus \cite{Grubb}. For Euclidean balls, Bordag, Elizalde
and Kirsten computed heat coefficients \cite{BEK}, and Bordag, Geyer,
Kirsten and Elizalde evaluated zeta determinants in dimensions two
through six \cite{BGKE}. Corollaries~\ref{cor:three} and~\ref{cor:four}
recover, by integration of the Green function, the finite parts at
\(s=1\) obtained from the small-mass expansions of Fucci and Kirsten
\cite{FucciKirsten} for the unit balls in dimensions three and four.

Section~\ref{sec:critical-proofs} proves the critical trace formula,
the stability estimate, and the expansion at the disk.
Section~\ref{sec:inverse-proofs} proves the boundary correction
formula and evaluates it in dimensions three and four.

\section{Proofs for the critical trace and stability of the ball}
\label{sec:critical-proofs}

\subsection{The critical trace formula}

On an arbitrary bounded open set we use the Dirichlet realization
of \(-\Delta\) associated with the energy form
\(\int_\Omega|\nabla u|^2\dd x\) on \(H^1_0(\Omega)\), the closure
of \(C_c^\infty(\Omega)\) in \(H^1(\Omega)\). Its operator domain is
\[
 \mathcal D(P_\Omega)=
 \{u\in H^1_0(\Omega):\Delta u\in L^2(\Omega)\},
\]
where \(\Delta\) is taken in the sense of distributions. For \(t>0\)
the heat semigroup multiplies the \(j\)th eigenfunction by
\(e^{-t\lambda_j}\), and its integral kernel satisfies
\[
 (e^{-tP_\Omega}f)(x)=\int_\Omega k_\Omega(t,x,y)f(y)\dd y
 \quad\text{for almost every }x\in\Omega .
\]
We write \(N_\Omega(\Lambda)=\#\{j:\lambda_j\le\Lambda\}\) for the
eigenvalue counting function.

\begin{proof}[Proof of Theorem~\ref{thm:critical}]
Write $A=A_\Omega$ and $a=|\Omega|(4\pi)^{-p}=pA\Gamma(p)$.
Extension by zero into a containing ball gives the compact Sobolev
embedding and the Poincar\'e inequality on $H^1_0(\Omega)$, so
$\lambda_1>0$. The Dirichlet heat kernel is the transition density
of Brownian motion with generator $\Delta$, killed at the first
exit. A path that stays in $D$ up to time $t$ also stays in any
open set $E$ containing $D$. The densities are continuous in the
interior, so
\begin{equation}\label{eq:crit-proof-kernel-order}
 0\le k_D(t,x,y)\le k_E(t,x,y),\qquad x,y\in D,\quad t>0.
\end{equation}
Take $D=\Omega$ and $E=\R^d$, whose heat kernel is
$k_0(t,x,y)=(4\pi t)^{-p}e^{-|x-y|^2/(4t)}$. Setting $y=x$
and integrating over $x\in\Omega$ gives Kac's bound
\cite[arXiv version, p.~1, Eq.~(1)]{GeisingerWeidl},
\begin{equation}\label{eq:crit-proof-trace-bounds}
 0\le Z_\Omega(t)=\int_\Omega k_\Omega(t,x,x)\dd x
 \le |\Omega|(4\pi t)^{-p}=at^{-p}.
\end{equation}
For $t\ge1$, split the semigroup into factors at times
$1/2$, $t-1$, and $1/2$. The middle factor has $L^2$ operator
norm $e^{-(t-1)\lambda_1}$, so Cauchy--Schwarz gives
\[
 k_\Omega(t,x,y)\le e^{-(t-1)\lambda_1}
 \sqrt{k_\Omega(1,x,x)k_\Omega(1,y,y)}
 \le (4\pi)^{-p}e^{-(t-1)\lambda_1}.
\]

Subtract the volume term $at^{-p}$ on $(0,1)$ and put
\begin{equation}\label{eq:J}
 J=\frac1{\Gamma(p)}
 \left[\int_0^1 t^{p-1}\bigl(Z_\Omega(t)-at^{-p}\bigr)\dd t
       +\int_1^\infty t^{p-1}Z_\Omega(t)\dd t\right].
\end{equation}
The first integrand is nonpositive and the second integral is finite.
Thus $J\in\R\cup\{-\infty\}$.

Fix $\eta>0$ and put $s=p+\eta$. For each $j$, the change of
variables $u=t\lambda_j$ gives
\[
 \int_0^\infty t^{s-1}e^{-t\lambda_j}\dd t
 =\lambda_j^{-s}\int_0^\infty u^{s-1}e^{-u}\dd u
 =\Gamma(s)\lambda_j^{-s}.
\]
The integrands are nonnegative, so Tonelli's theorem gives
\[
 \Gamma(s)\zeta_\Omega(s)
 =\int_0^\infty t^{s-1}\sum_{j\ge1}e^{-t\lambda_j}\dd t
 =\int_0^\infty t^{s-1}Z_\Omega(t)\dd t.
\]
On $(0,1)$ the free term contributes
$a\int_0^1 t^{s-p-1}\dd t=a\int_0^1 t^{\eta-1}\dd t=a/\eta$.
Splitting at $t=1$ therefore gives
$\Gamma(s)\zeta_\Omega(s)=a/\eta+I_\eta+L_\eta$, where
\[
 I_\eta=\int_0^1t^{s-1}\bigl(Z_\Omega(t)-at^{-p}\bigr)\dd t,
 \qquad L_\eta=\int_1^\infty t^{s-1}Z_\Omega(t)\dd t.
\]
The absolute value of the integrand in $I_\eta$ is bounded by
$at^{\eta-1}$. As $\eta\downarrow0$, $t^\eta$ increases to $1$ on
$(0,1)$, so monotone convergence applies to $-I_\eta$. Exponential
decay gives dominated convergence for $L_\eta$. Hence
$(I_\eta+L_\eta)/\Gamma(p+\eta)\to J$. Using
$a/\Gamma(p+\eta)=pA(1-\eta\psi(p)+O(\eta^2))$, we obtain
\begin{equation}\label{eq:crit-proof-zeta-limit}
 \lim_{\eta\downarrow0}
 \left(\zeta_\Omega(p+\eta)-\frac{pA}{\eta}\right)
 =J-pA\psi(p).
\end{equation}

For the ordered trace, consider the spectral partial sum and its
heat regularization,
\[
 S(\Lambda)=\sum_{\lambda_j\le\Lambda}\lambda_j^{-p},
 \qquad
 \widetilde S(\Lambda)=\frac1{\Gamma(p)}
       \int_{1/\Lambda}^\infty t^{p-1}Z_\Omega(t)\dd t .
\]
For $\Lambda\ge1$, the expression
$\widetilde S(\Lambda)-pA\log\Lambda$ is precisely \eqref{eq:J}
with the first integral taken from $1/\Lambda$ to $1$. It
therefore decreases to $J$. To recover $S$ from this limit,
observe that the heat regularization is an average of $S$.
Indeed, after the substitution $v=t\lambda_j$, the $j$th term
is integrated over $v\ge\lambda_j/\Lambda$. Summing gives
\begin{equation}\label{eq:crit-proof-cutoff-average}
 \widetilde S(\Lambda)=\frac1{\Gamma(p)}
       \int_0^\infty v^{p-1}e^{-v}S(\Lambda v)\dd v .
\end{equation}

Put $F(L)=N_\Omega(L)/L^p$. The leading Weyl law gives $F(L)\to A$
as $L\to\infty$ \cite[Theorem~1]{Geisinger}. For arbitrary open
$\Omega$, the upper bound applies to zero extensions from
$H^1_0(\Omega)$ by the variational principle. For the lower bound
one can take finite unions of interior cubes with total volume
arbitrarily close to $|\Omega|$. Since $N_\Omega$ vanishes below
$\lambda_1$, $F$ is bounded on $(0,\infty)$. Integrating
$t^{-p}\dd N_\Omega(t)$ by parts gives
$S(L)=F(L)+p\int_0^L F(t)\dd t/t$. Hence for every $v>0$,
\[
 S(\Lambda v)-S(\Lambda)
 =F(\Lambda v)-F(\Lambda)
    +p\int_1^v F(\Lambda u)\frac{\dd u}{u}.
\]
For fixed $v$ the right-hand side tends to $pA\log v$, and its
absolute value is at most $\|F\|_\infty(2+p|\log v|)$.
This bound is integrable against $v^{p-1}e^{-v}\dd v$.
Subtracting $S(\Lambda)$ from \eqref{eq:crit-proof-cutoff-average}
and applying dominated convergence gives
\[
 \lim_{\Lambda\to\infty}
 \bigl(\widetilde S(\Lambda)-S(\Lambda)\bigr)
 =\frac{pA}{\Gamma(p)}\int_0^\infty v^{p-1}e^{-v}\log v\dd v
 =pA\psi(p).
\]
Consequently
\begin{equation}\label{eq:crit-proof-sharp-limit}
 \lim_{\Lambda\to\infty}\bigl(S(\Lambda)-pA\log\Lambda\bigr)
 =J-pA\psi(p).
\end{equation}

For $0<\varepsilon<1$, the inequalities
$N_\Omega((1-\varepsilon)\lambda_n)<n\le N_\Omega(\lambda_n)$
and Weyl's law give $n\sim A\lambda_n^p$ by letting
$\varepsilon\downarrow0$. Thus even at a multiple eigenvalue,
\[
 S(\lambda_n)-\sum_{j=1}^n\lambda_j^{-p}
 =\lambda_n^{-p}\bigl(N_\Omega(\lambda_n)-n\bigr)=o(1).
\]
Since $p\log\lambda_n=\log n-\log A+o(1)$ and
$\sum_{j=1}^n j^{-1}=\log n+\gamma+o(1)$,
\eqref{eq:crit-proof-sharp-limit} gives
\begin{equation}\label{eq:TviaJ}
 \T_d(\Omega)=J-pA\psi(p)-A(\log A+\gamma).
\end{equation}

The Gaussian bound at zero and the exponential bound at infinity
give convergence of the integral defining $K_p(x,y)$ for $x\ne y$.
Fix $x\in\Omega$, put $r=\dist(x,\partial\Omega)$, and let $\tau$
be the first exit time from $\Omega$. The strong Markov property
at $\tau$ gives
\begin{equation}\label{eq:crit-proof-hunt}
 k_0(t,x,y)-k_\Omega(t,x,y)
 =\mathbb E_x\!\left[\mathbf1_{\{\tau<t\}}
                        k_0(t-\tau,X_\tau,y)\right].
\end{equation}
If $|x-y|<r/2$, then $|X_\tau-y|\ge r/2$ on $\{\tau<t\}$.
The right-hand side is bounded by
\[
 (4\pi)^{-p}\sup_{u>0}u^{-p}e^{-r^2/(16u)}
 \le C_d r^{-d}.
\]
Thus $t^{p-1}(k_0-k_\Omega)$ has an integrable majorant on
$(0,1)$ uniform for $y$ near $x$. On $(1,\infty)$ the
spectral gap supplies the majorant for $t^{p-1}k_\Omega$.

For $\rho=|x-y|$, the free part of the kernel integral on
$(0,1)$ is
\[
 c_d\int_0^1 e^{-\rho^2/(4t)}\frac{\dd t}{t}
 =c_d\int_{\rho^2/4}^\infty e^{-v}\frac{\dd v}{v}
 =-2c_d\log\rho+c_d(\log4-\gamma)+o(1)
 \qquad(\rho\downarrow0).
\]
Passing to the diagonal in the remaining integrals by dominated
convergence now gives
\begin{equation}\label{eq:crit-proof-pointwise-regular-part}
\begin{aligned}
 m_p(x)={}&c_d(\log4-\gamma)
 +\frac1{\Gamma(p)}\int_0^1 t^{p-1}
       \bigl(k_\Omega(t,x,x)-(4\pi t)^{-p}\bigr)\dd t\\
 &+\frac1{\Gamma(p)}\int_1^\infty t^{p-1}k_\Omega(t,x,x)\dd t .
\end{aligned}
\end{equation}
The first integral is nonpositive and the second is bounded
uniformly in $x$. Hence $m_p$ is measurable and bounded above.
Applying Tonelli's theorem to the two integrals separately, with
the sign of the first reversed, yields
\begin{equation}\label{eq:crit-proof-spatial-identity}
 \int_\Omega m_p(x)\dd x=J+pA(\log4-\gamma).
\end{equation}
This identity also holds when $J=-\infty$. Together with
\eqref{eq:crit-proof-zeta-limit} and \eqref{eq:TviaJ} it proves
\eqref{eq:critical}.

Finally, \eqref{eq:crit-proof-pointwise-regular-part} and domain
monotonicity give, for bounded open sets $D\subset E$ and $x\in D$,
\[
 m_{p,E}(x)-m_{p,D}(x)
 =\frac1{\Gamma(p)}\int_0^\infty t^{p-1}
        \bigl(k_E(t,x,x)-k_D(t,x,x)\bigr)\dd t\ge0.
\]
By heat-kernel scaling, the substitution $t=s^2u$ in the integral
for $K_p$ gives a factor $s^{2p-d}=1$. Thus
$K_{p,x_0+sD}(x_0+s\xi,x_0+s\zeta)=K_{p,D}(\xi,\zeta)$.
The logarithm in the definition of the regular part therefore gives
$m_{p,B_s(x)}(x)=\beta_d+2c_d\log s$, where $\beta_d=m_{p,B_1}(0)$.
Taking $R>\operatorname{diam}\Omega$ and comparing with the balls
$B_{r(x)}(x)\subset\Omega\subset B_R(x)$, where
$r(x)=\dist(x,\partial\Omega)$, yields
\begin{equation}\label{eq:crit-proof-distance-bounds}
 \beta_d+2c_d\log r(x)\le m_p(x)\le\beta_d+2c_d\log R.
\end{equation}
Since $|\Omega|<\infty$ and $m_p$ is bounded above, its integral
is finite exactly when $m_p\in L^1(\Omega)$. The lower bound gives
this integrability whenever $\log^+(1/r)\in L^1(\Omega)$.
\end{proof}

\subsection{Stability at fixed volume}

\begin{proof}[Proof of Theorem~\ref{thm:stable}]
On replacing \(\Omega\) by \(\rho\Omega\), both
\(\lambda_j^{-p}\) and \(A_\Omega/j\) acquire the factor \(\rho^d\).
Eigenvalue ratios and Fraenkel asymmetry are invariant under the
same scaling. We may therefore take \(B\) to be the unit ball.
Subtracting \eqref{eq:TviaJ} for \(\Omega\) from the same identity
for \(B\) proves \eqref{eq:heat-deficit}.
By Luttinger's heat-trace inequality \cite{Luttinger},
\(Z_\Omega(t)\le Z_B(t)\) for every \(t>0\). Baernstein
\cite[Sec.~8.6, Theorem~8.9]{Baernstein} gives a proof, and Geisinger
and Weidl \cite[arXiv version, p.~3, Eq.~(7)]{GeisingerWeidl} state
the comparison for every open set of finite volume. Since the
integrand in \eqref{eq:heat-deficit} is nonnegative, restricting the
integral to any time interval gives a lower bound for the deficit.

Write \(a=\lambda_1(B)\) and \(\delta=\lambda_1(\Omega)-a\).
The second Dirichlet eigenvalue of any open set of volume \(|B|\)
is at least \(2^{2/d}a\) by the Hong--Krahn--Szego inequality
\cite[Theorem~3.2]{BrascoFranzina}.
Indeed, on a connected smooth component a second eigenfunction
changes sign by orthogonality to the positive first eigenfunction.
Testing with its positive and negative parts gives two disjoint
nodal sets on which the Rayleigh quotients equal \(\lambda_2\).
If the first two eigenfunctions come from different components,
use those components, whose first eigenvalues are at most
\(\lambda_2\). In either case the smaller set has volume at most
\(|B|/2\), so Faber--Krahn gives the bound by scaling. For
arbitrary open sets, min--max and density of compactly supported
test functions give convergence of the first two eigenvalues
along a smooth inner exhaustion. The same bound then follows
by volume convergence.

Choose numbers \(a<b<b'<2^{2/d}a\), choose
\(0<\delta_0<b-a\), and fix a smooth function \(\chi\) on
\((0,\infty)\) which is zero on \((0,b]\) and one on \([b',\infty)\).
For \(0\le\delta\le\delta_0\), summing
\(f_t(\lambda)=\chi(\lambda)e^{-t\lambda}\) over the spectrum
therefore gives precisely the heat contribution of the excited
eigenvalues, both for \(B\) and for \(\Omega\).

We apply the spectral sum estimate of Bucur, Lamboley, Nahon and
Prunier \cite[Proposition~6.3]{BLNP} to \(f_t\) and \(-f_t\).
In their estimate the relevant seminorm is
\[
 \mathcal B_d(f)=
 \sum_{j\ge1}\left(
    j^{7+8/d}\sup_{\lambda\ge \ell_d j^{2/d}}|f'(\lambda)|
   +j^{6+10/d}\sup_{\lambda\ge \ell_d j^{2/d}}|f''(\lambda)|
 \right)
\]
for a dimensional lower-bound constant \(\ell_d>0\). This bounds
the absolute difference of the two spectral sums by
\(C_d\mathcal B_d(f)\delta\). The derivatives of \(f_t\) are
\(e^{-t\lambda}(\chi'-t\chi)\) and
\(e^{-t\lambda}(\chi''-2t\chi'+t^2\chi)\). They vanish below
\(b\), and above \(b\) they are bounded by \(C(1+t^2)e^{-t\lambda}\).
For \(t\ge1\) their suprema on
\(\lambda\ge\ell_d j^{2/d}\) are bounded by
\[
 C(1+t^2)e^{-bt}\exp\bigl(-(\ell_d j^{2/d}-b)_+\bigr).
\]
The exponential in \(j^{2/d}\) makes the weighted series for
\(\mathcal B_d\) summable. Thus for \(t\ge1\) and
\(0\le\delta\le\delta_0\),
\[
 \left|\sum_{j\ge2}
      (e^{-t\lambda_j(\Omega)}-e^{-t\lambda_j(B)})\right|
 \le C_d\delta(1+t^2)e^{-bt}.
\]
The difference of the ground-state terms is
\[
 e^{-at}-e^{-(a+\delta)t}
 =t\int_a^{a+\delta}e^{-st}\dd s
 \ge\delta t e^{-(a+\delta_0)t}.
\]
For all sufficiently large \(t\) the excited-state bound is
at most half this last quantity, because
\((1+t^2)t^{-1}e^{-(b-a-\delta_0)t}\to0\).
Fix such a time \(t_0\). Restricting the integral in
\eqref{eq:heat-deficit} to \([t_0,t_0+1]\) gives the lower bound
\(c_d'\delta\).

For \(\delta\ge\delta_0\) the bound
\(Z_\Omega(t)\le Z_\Omega(1)e^{-(a+\delta_0)(t-1)}\) and the
bound \eqref{eq:crit-proof-trace-bounds} on \(Z_\Omega(1)\) give
\(Z_\Omega(t)\le e^{-at}/2\) for all sufficiently large \(t\).
For some \(T\) depending only on \(d\), we thus have
\(Z_B(t)-Z_\Omega(t)\ge e^{-at}/2\) on \([T,T+1]\).
This interval gives a positive dimensional lower bound in
\eqref{eq:heat-deficit}.

To obtain \eqref{eq:large-gap}, put \(\mu=\lambda_1(\Omega)\).
For \(\mu\ge1\), restrict the integral in \eqref{eq:heat-deficit}
to \(1/\mu\le t\le1\). On that interval
\begin{align*}
 Z_B(t)&=|B|(4\pi t)^{-p}+O_d(t^{-p+1/2}),\\
 Z_\Omega(t)&\le e^{-\mu t/2}Z_\Omega(t/2)
        \le |B|(2\pi t)^{-p}e^{-\mu t/2}.
\end{align*}
The two error integrals are bounded uniformly in \(\mu\):
the first by integration of \(t^{-1/2}\), and the second by
\(\int_1^\infty e^{-u/2}\dd u/u\). The leading integral equals
\(c_d|B|\log\mu\). This proves \eqref{eq:large-gap}, after increasing
the constant to account for the fixed value \(a\), and also covers
\(\mu<1\) by nonnegativity of the deficit.

For \(0\le\delta\le\delta_0\), use
\(\log(\mu/a)\le\delta/a\). For \(\mu\) above a fixed dimensional
threshold \(M\), the positive logarithmic term in \eqref{eq:large-gap}
dominates twice the additive constant. For
\(a+\delta_0\le\mu\le M\), the lower bound on a fixed time interval
is positive and \(\log(\mu/a)\le\log(M/a)\). These three estimates
give the first inequality of \eqref{eq:stability}. The sharp
quantitative Faber--Krahn inequality
\cite{BrascoDePhilippisVelichkov} gives \(\delta\ge k_d\A(\Omega)^2\)
in the present normalization. Since \(0\le\A(\Omega)\le2\),
\[
 \log(\mu/a)\ge\log\bigl(1+(k_d/a)\A(\Omega)^2\bigr)
 \ge \frac{k_d/a}{1+4k_d/a}\A(\Omega)^2.
\]
Scaling back proves the bounds for arbitrary volume.

For optimality of the large-gap coefficient, take \(\Omega_k\)
to be a union of \(k\) disjoint equal balls of total volume
\(|B|\). Scaling and additivity give
\(\zeta_{\Omega_k}(s)=k^{1-2s/d}\zeta_B(s)\) for \(\operatorname{Re}s>d/2\),
the equal-scale case of the spectral factorization for disjoint
scaled copies \cite[Sec.~1.4, Eq.~(1.46)]{LapidusVF}.
The functional \(J\) of \eqref{eq:J} is additive on this
union. If \(A=A_B\), each component has Weyl coefficient \(A/k\)
and critical trace \(\T_d(B)/k\) by scaling. Applying
\eqref{eq:TviaJ} to the components and their union gives
\(\T_d(\Omega_k)=\T_d(B)-A\log k\). Since
\(\lambda_1(\Omega_k)/\lambda_1(B)=k^{2/d}\),
\[
 \T_d(B)-\T_d(\Omega_k)
   =A\log k=c_d|B|\log\frac{\lambda_1(\Omega_k)}{\lambda_1(B)}.
\]
Letting \(k\to\infty\) proves the assertion.
\end{proof}

\subsection{Finiteness and the planar trace}

\begin{corollary}\label{cor:holder-finite}
Let \(\Omega\subset\R^d\) be a nonempty bounded open set and put
\(V(t)=|\{x\in\Omega:\dist(x,\partial\Omega)<t\}|\).
If \(V(t)=O(t^\beta)\) as \(t\downarrow0\) for some \(\beta>0\),
then \(\T_d(\Omega)\) is finite. In particular, this holds for bounded
Lipschitz domains and, more generally, when the boundary is locally
the graph of a H\"older function of positive exponent.
\end{corollary}

\begin{proof}
By Tonelli's theorem,
\[
 \int_\Omega\log^+\!\frac{1}{\dist(x,\partial\Omega)}\dd x
   =\int_0^1 V(t)\frac{\dd t}{t}.
\]
This is finite under the stated bound, so Theorem~\ref{thm:critical}
applies. For the graph case, cover the compact boundary by finitely
many smaller cylinders with closures inside the graph charts. Use
the minimum \(\alpha\in(0,1]\) of the H\"older exponents. For \(t\)
small, any \(x\) within distance \(t\) of the boundary has a point
\(y=(y',\varphi(y'))\) in a smaller cylinder with \(|x-y|<t\).
Then \(x\) lies in the corresponding graph chart and
\(|x_d-\varphi(x')|\le t+ C|x'-y'|^\alpha\le (1+C)t^\alpha\).
Over the bounded base of each chart this strip has volume
\(O(t^\alpha)\). Summing gives the required bound on \(V(t)\).
\end{proof}

In the plane \(K_1\) is the Dirichlet Green function \(G_\Omega\), so
\[
 m_1(z)=\lim_{w\to z}
       \left(G_\Omega(z,w)+\frac{1}{2\pi}\log|z-w|\right).
\]
In terms of \(m_1\), formula \eqref{eq:dostanic} extends as follows.

\begin{corollary}\label{cor:planar-finite}
In dimension two, \(\T_2\) is given by
\begin{equation}\label{eq:planar-trace}
 \T_2(\Omega)=\int_\Omega m_1(x)\dd x+
      \frac{|\Omega|}{4\pi}
            \left(\gamma+\log\frac{\pi}{|\Omega|}\right).
\end{equation}
For a bounded simply connected planar domain, this trace is finite if
and only if
\[
 \int_\Omega\log^+(1/\dist(x,\partial\Omega))\dd x<\infty.
\]
\end{corollary}

\begin{proof}
Set \(p=1\) and use \(\psi(1)=-\gamma\) in \eqref{eq:critical}.
For the finiteness criterion, assume that \(\Omega\) is simply
connected. The Green function of the disk and conformal invariance
give \(m_1(x)=(2\pi)^{-1}\log r_\Omega(x)\), where \(r_\Omega\) is
the conformal radius. The Koebe quarter theorem and domain
monotonicity give
\(\dist(x,\partial\Omega)\le r_\Omega(x)\le4\dist(x,\partial\Omega)\)
\cite{Duren}. The criterion follows from \eqref{eq:planar-trace}.
\end{proof}

Chaudhuri and Ferrari compare the regular part of the Dirichlet Green
function with its zeta regularization on a disk with a smooth metric
\cite[Eqs.~(8.10)--(8.13)]{ChaudhuriFerrari}. For a smooth simply
connected planar domain \(\Omega\), their identity reads
\[
 \FP_{s=1}\zeta_\Omega(s)
 =\int_\Omega m_1(x)\dd x
  +\frac{|\Omega|}{2\pi}(\gamma-\log 2).
\]

The Laurent constant at \(s=1\) printed in \cite[p.~1163]{Dostanic}
equals \(\T_2(\Omega)+A_\Omega\gamma\).
The ordered subtraction corresponds to subtracting
\(A_\Omega^s\zeta_{\mathrm R}(s)\) from \(\zeta_\Omega(s)\), where
\(\zeta_{\mathrm R}\) is the Riemann zeta function. Its expansion is
\[
 A_\Omega^s\zeta_{\mathrm R}(s)
 =\frac{A_\Omega}{s-1}
   +A_\Omega(\gamma+\log A_\Omega)+O(s-1).
\]
Thus \eqref{eq:critical} adds \(A_\Omega\log A_\Omega\) to the
printed Laurent constant.
For the unit disk, \eqref{eq:dostanic} gives
\(\T_2(\D)=(\gamma-2)/4\). Since \(A_{\D}=1/4\),
\eqref{eq:critical} yields \(\FP_{s=1}\zeta_{\D}(s)=(\gamma-1-\log 2)/2\).
Chaudhuri and Ferrari obtain this finite part by summing angular modes
and again by integrating the zeta-regularized diagonal of the Green
function \cite[Eqs.~(7.9) and~(8.18)]{ChaudhuriFerrari}.

\begin{figure}[!htbp]
\centering
\IfFileExists{figures/primjer-2-4.pdf}{%
  \includegraphics[width=\linewidth]{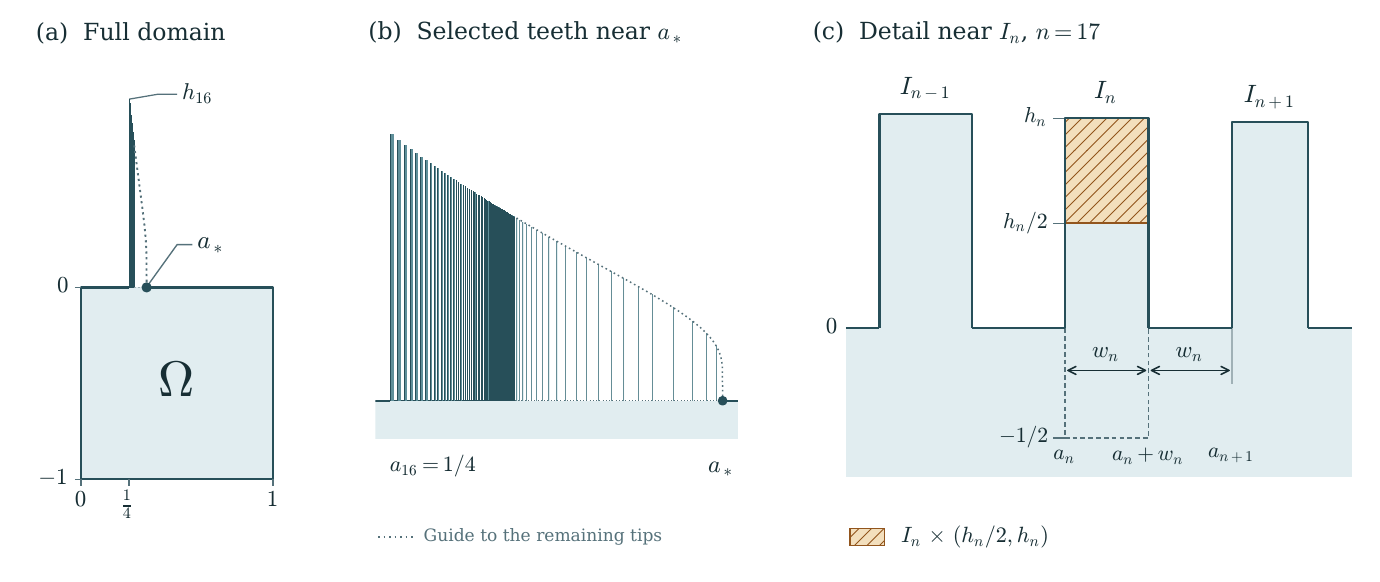}%
}{%
  \fbox{\parbox[c][30mm][c]{0.92\linewidth}{%
    \centering
    \textit{Original figure file not supplied.}\\[1ex]
    \small Place \texttt{primjer-2-4.pdf} in the \texttt{figures} folder
    to display the original illustration here.%
  }}%
}
\caption{The Jordan domain of Example~\ref{ex:divergent-planar}.
Panel (b) shows selected teeth and a dotted guide through the remaining
tips. In panel (c) the hatching marks \(I_n\times(h_n/2,h_n)\).}
\label{fig:jordan-comb}
\end{figure}

\begin{example}[A Jordan domain with trace \(-\infty\)]\label{ex:divergent-planar}
For \(n\ge16\), set
\[
 w_n=\frac{1}{8n(\log n)^2},\qquad
 h_n=\frac{1}{\log\log n},\qquad
 a_n=\frac14+2\sum_{k=16}^{n-1}w_k.
\]
Let \(I_n=(a_n,a_n+w_n)\) and define
\[
 \Omega=\bigl((0,1)\times(-1,0)\bigr)
    \,\cup\,\bigcup_{n\ge16}\bigl(I_n\times(-1/2,h_n)\bigr).
\]
The intervals lie in \((0,1/2)\), since
\(2\sum_{n\ge16}w_n\le 1/(4\log 15)<1/4\).
The gap after \(I_n\) has length \(w_n\). The added rectangles
overlap the base, and the boundary is obtained by replacing each
\(\overline{I_n}\times\{0\}\) with the other three sides of
\(\overline{I_n}\times[0,h_n]\). These replacements are disjoint.
Their diameters tend to zero at the sole accumulation point,
so the resulting boundary is a simple closed curve.
Figure~\ref{fig:jordan-comb} shows the accumulation at \((a_\ast,0)\),
where \(a_\ast=\lim_{n\to\infty}a_n\).

On \(I_n\times(h_n/2,h_n)\) the distance to a vertical side
is at most \(w_n/2\). The logarithmic distance integral therefore
satisfies
\[
 \int_\Omega\log^+\frac{1}{\dist(x,\partial\Omega)}\dd x
 \ \ge\ \frac12\sum_{n\ge16}w_nh_n\log\frac{2}{w_n}
 \ \ge\ \frac1{16}\sum_{n\ge16}\frac1{n\log n\log\log n}
 \ =\ +\infty.
\]
Corollary~\ref{cor:planar-finite} gives \(\T_2(\Omega)=-\infty\).
\end{example}

\subsection{The expansion at the disk}

\begin{proof}[Proof of Theorem~\ref{thm:hessian}]
The Koebe estimate \(r_\Omega(w)\le4\dist(w,\partial\Omega)\)
and continuity of \(r_\Omega\) show that its maximum is attained
in \(\Omega\). Since \(r_\Omega(f(z))=(1-|z|^2)|f'(z)|\), our
normalization gives \(f'(0)=r_{\max}\). For \(\xi\in\{1,i\}\), the
function \(t\mapsto r_\Omega(f(t\xi))\) has a maximum at zero, so
\[
 0=\left.\frac{d}{dt}\bigl[(1-t^2)|f'(t\xi)|\bigr]\right|_{t=0}
   =\operatorname{Re}\bigl(\xi f''(0)\bigr).
\]
Taking \(\xi=1\) and then \(\xi=i\) gives \(f''(0)=0\).

Write \(f'=f'(0)(1+g)\), so \(g(0)=g'(0)=0\).
Angular integration gives \(\int_\D g\dd\sigma=0\) and
\(\int_\D |g|^2\dd\sigma=\sum_{n\ge2}|a_n|^2/(n+1)\).
The area formula then gives
\(1=\int_\D |f'|^2\dd\sigma=f'(0)^2(1+\mu)\), so in particular
\(r_{\max}^2=f'(0)^2=(1+\mu)^{-1}\).
Set \(U=|1+g|^2\) and \(J=U/(1+\mu)=|f'|^2\).
Changing variables in \eqref{eq:planar-trace} and using the
conformal radius identity gives
\begin{equation}\label{eq:entropy}
 \T_2(\Omega)-\frac{\gamma}{4}
 =\frac12\int_\D J\log(1-|z|^2)\dd\sigma
       +\frac14\int_\D J\log J\dd\sigma.
\end{equation}
Here \(\tfrac12\log J=\log|f'|\) and the area constant in
\eqref{eq:planar-trace} is \(\gamma/4\) for both domains.
If \(w(z)=(1-|z|^2)^2J(z)\) and
\(\dd\nu=(1-|z|^2)^{-2}\dd\sigma\), the right-hand side of
\eqref{eq:entropy} is \(\tfrac14\int_\D w\log w\,\dd\nu\).
With \(J=|f'|^2\), the function \(w\) is the density used in the unweighted
Bergman concentration problem studied by G\'omez, Kalaj,
Melentijevi\'c and Ramos \cite[Theorem~1.2]{GKMR}.

The single-integral form of \eqref{eq:entropy} follows directly from
the conformal radius identity, so it also holds without the smallness
assumption, with \(-\infty\) allowed. Applying Melentijevi\'c's
stability theorem \cite[Theorem~1]{Melentijevic} to \(f'\) in the
unweighted Bergman space with \(G(t)=t\log t\) gives
\[
 \T_2(\D)-\T_2(\Omega)\ge c(1-r_{\max}^2)
\]
for a universal \(c>0\). In fact, the squared Bergman distance
from \(f'\) to the unimodular multiples of the normalized kernels is
\(2(1-r_{\max})\ge 1-r_{\max}^2\), by the reproducing property.

The first term is diagonal in the monomial basis because the
weight is radial. Its moments are
\[
 \int_\D |z|^{2n}\log(1-|z|^2)\dd\sigma
   =\int_0^1 u^n\log(1-u)\dd u
   =-\frac{H_{n+1}}{n+1}.
\]
Indeed, integrate by parts using the antiderivative
\((u^{n+1}-1)/(n+1)\). The boundary terms vanish and the quotient
\((1-u^{n+1})/(1-u)\) sums to \(1+u+\dots+u^n\).
Since \(\int_\D U\dd\sigma=1+\mu\), the entropy of \(U\) is
\[
 \Ent(U)=\int_\D U\log U\dd\sigma-(1+\mu)\log(1+\mu).
\]
The difference between \eqref{eq:entropy} on the disk and on
\(\Omega\) is
\begin{equation}\label{eq:exactplanar}
 \frac{1}{2(1+\mu)}
 \sum_{n\ge2}(H_{n+1}-1)\frac{|a_n|^2}{n+1}
 -\frac{\Ent(U)}{4(1+\mu)}.
\end{equation}
The angular integral eliminates all mixed terms in the first
sum. Its passage to the radial integral is justified by
monotone convergence for the sum of the nonnegative weighted
coefficients, and finiteness follows here from boundedness of \(g\).

Take \(\eta_0\le1/2\). To expand the entropy, let
\[
 F(w)=(1+w)\log(1+w)
      =w+\sum_{k\ge2}\frac{(-1)^k}{k(k-1)}w^k,\qquad |w|<1.
\]
The logarithm here has its power-series branch at zero.
Since \(\log U=2\operatorname{Re}\log(1+g)\), we have
\(U\log U=2\operatorname{Re}[(1+\overline g)F(g)]\).
The holomorphic function \(F(g)\) has zero area mean because
its value at \(0\) is zero. Thus
\begin{align*}
 \int_\D U\log U\dd\sigma
 &=2\mu+2\operatorname{Re}
       \sum_{k\ge2}\frac{(-1)^k}{k(k-1)}
       \int_\D g^k\overline g\dd\sigma\\
 &=2\mu+\operatorname{Re}\int_\D g^2\overline g\dd\sigma+O(\eta^2\mu).
\end{align*}
The second line follows from
\(\bigl|\int_\D g^k\overline g\dd\sigma\bigr|\le\eta^{k-1}\mu\)
for every \(k\ge2\). Also,
\((1+\mu)\log(1+\mu)=\mu+O(\mu^2)\), where
\(\mu^2\le\eta^2\mu\). Substituting the resulting entropy expansion
in \eqref{eq:exactplanar} proves \eqref{eq:hessian}.

Since \(H_3-3/2=1/3\) and the cubic term is bounded by
\(\eta\mu/[4(1+\mu)]\), for \(\mu>0\) we get
\[
 \frac{\T_2(\D)-\T_2(\Omega)}{1-r_{\max}^2}
 =\frac16+
   \frac{1}{2\mu}\sum_{n\ge3}(H_{n+1}-H_3)
                      \frac{|a_n|^2}{n+1}+O(\eta).
\]
The summands are nonnegative. This proves \eqref{eq:radius} and
\eqref{eq:pure}. If \(\mu=0\), both deficits vanish.
To see optimality take \(g(z)=\alpha z^2\), with \(0<|\alpha|<1\)
and \(\alpha\to0\). The normalized primitive is univalent, since
the difference quotient of \(z+\alpha z^3/3\) differs from \(1\)
by at most \(|\alpha|\) for two points in the closed disk.
Moreover, \((1-|z|^2)|1+\alpha z^2|\le1\), so zero is a
maximizing conformal center.

More generally, when \(g(z)=\alpha z^n\) for any \(n\ge2\) and
\(|\alpha|<1\), the primitive is univalent by the same
difference quotient bound. The center condition follows from
\(|z|^n\le |z|^2\). In the entropy calculation all
\(\int_\D g^k\overline g\dd\sigma\) with \(k\ge2\) vanish by angular
orthogonality, so \(\int_\D U\log U\dd\sigma=2\mu\) exactly. Inserting
this value in \eqref{eq:exactplanar} gives the single-mode identity
\begin{equation}\label{eq:single-mode}
 \T_2(\D)-\T_2(\Omega)
 =\frac{(H_{n+1}-2)\mu}{2(1+\mu)}
     +\frac14\log(1+\mu),
 \qquad \mu=\frac{|\alpha|^2}{n+1}.
\end{equation}
\end{proof}

\begin{corollary}\label{cor:planar-exponent}
The exponent \(2\) of \(\A(\Omega)\) in \eqref{eq:stability} is
optimal in dimension two, even for analytic Jordan boundaries.
Along the family \(f_\varepsilon(z)=(z+\varepsilon z^3)/
\sqrt{1+3\varepsilon^2}\), the ratio of the trace deficit to
\(\A(f_\varepsilon(\D))^2\) tends to \(\pi^2/32\).
\end{corollary}

\begin{proof}
For real small \(\varepsilon\), let
\(f_\varepsilon(z)=(z+\varepsilon z^3)/\sqrt{1+3\varepsilon^2}\)
and \(\Omega_\varepsilon=f_\varepsilon(\D)\). The same difference
quotient argument proves univalence for \(3|\varepsilon|<1\),
and zero is a maximizing conformal center by the preceding proof.
With \(n=2\) and \(\mu=3\varepsilon^2\), \eqref{eq:single-mode} gives
\(\T_2(\D)-\T_2(\Omega_\varepsilon)
=\varepsilon^2/2-3\varepsilon^4/8+O(\varepsilon^6)\).

The boundary parametrization is
\(e^{i\phi}(1+\varepsilon e^{2i\phi})/\sqrt{1+3\varepsilon^2}\).
Its polar angle is
\(\theta=\phi+\varepsilon\sin(2\phi)+O(\varepsilon^2)\), with
\(\mathrm d\theta/\mathrm d\phi=1+O(|\varepsilon|)\).
It can therefore be parametrized by polar angle, and its radius is
\(R_\varepsilon(\theta)=1+\varepsilon\cos(2\theta)+O(\varepsilon^2)\)
uniformly in \(\theta\). Integrating the area between this graph
and the unit circle gives
\[
 |\Omega_\varepsilon\mathbin{\triangle}\D|
 =\frac12\int_0^{2\pi}|R_\varepsilon(\theta)^2-1|\dd\theta
 =4|\varepsilon|+O(\varepsilon^2).
\]

To minimize over translations, let \(x\) be a center with
\(|\Omega_\varepsilon\mathbin{\triangle}(\D+x)|\le
|\Omega_\varepsilon\mathbin{\triangle}\D|\). Such centers
include a minimizer since the overlap is continuous in \(x\)
and vanishes for sufficiently large \(|x|\).
The triangle inequality gives
\(|(\D+x)\mathbin{\triangle}\D|=O(|\varepsilon|)\).
This forces \(x\to0\), by continuity and strict positivity of
the disk difference for \(x\ne0\). For small \(x\), the translated
disk contains the origin. Its radial graph in direction
\(\xi_\theta=(\cos\theta,\sin\theta)\) is
\[
 x\cdot\xi_\theta+\sqrt{1-|x|^2+(x\cdot\xi_\theta)^2}
 =1+x\cdot\xi_\theta+O(|x|^2).
\]
Consequently \(|(\D+x)\mathbin{\triangle}\D|=4|x|+O(|x|^2)\),
so \(x=O(|\varepsilon|)\) for all such centers.
The area difference with \(\Omega_\varepsilon\) is then
\[
 \int_0^{2\pi}|\varepsilon\cos(2\theta)-x\cdot\xi_\theta|\dd\theta
   +O(\varepsilon^2),
\]
uniformly in those \(x\). Pairing the angles \(\theta\) and
\(\theta+\pi\) and using \(|a-b|+|a+b|\ge2|a|\) bounds the
integral below by \(4|\varepsilon|\). The centered disk supplies
the matching upper bound. Thus
\(\A(\Omega_\varepsilon)=4|\varepsilon|/\pi+O(\varepsilon^2)\).
Together with the trace expansion this proves the claimed ratio
and the optimality of the exponent.
\end{proof}

\section{Proofs of the boundary correction formulas}
\label{sec:inverse-proofs}

\subsection{Comparison of the spectral and spatial finite parts}

The profiles \(b_j\) in \eqref{eq:profiles} are smooth and rapidly
decreasing in their second variable. The leading profile is
\(b_0(y,u)=-(4\pi)^{-d/2}e^{-u^2}\), by the half-space image formula.
Grieser's diagonal decomposition \cite[Thm.~3.1, Eqs.~(27)--(28)]{Grieser}
gives a boundary term smooth in \(\sqrt t\) and rapidly decreasing
in \(u=r/\sqrt t\). Taylor expansion in \(\sqrt t\), including the
factor \(J_\partial(y,\sqrt t\,u)\), gives \eqref{eq:profiles}.
In Euclidean space all the smooth interior
Taylor coefficients after the free constant vanish. Thus the
interior error is flat in \(t\), uniformly up to the boundary in
the smooth term of that expansion.

Since \(\Tr(P_\Omega^{-1}P_\Omega^{-s})
=\zeta_\Omega(1+s)\) for \(\operatorname{Re}s>d/2-1\), the finite part
\(\FP_{z=1}\zeta_\Omega(z)\) is Grubb's basic zeta coefficient
\(C_0(P_\Omega^{-1},P_\Omega)\)
\cite{Grubb}.

\begin{proof}[Proof of Theorem~\ref{thm:inverse}]
Put \(q(t)=(4\pi t)^{-d/2}\) and \(a=|\Omega|(4\pi)^{-d/2}\).
The integrated heat defect on \((0,1)\) is
\(Z_\Omega(t)-|\Omega|q(t)=O(t^{-(d-1)/2})\), by
\eqref{eq:profiles} and the collar change of variable \(u=r/\sqrt t\).
For \(\operatorname{Re}z>d/2\), the volume term subtracted on
\((0,1)\) in the Mellin formula contributes
\(a/[\Gamma(z)(z-d/2)]\). Its continuation to
\(\operatorname{Re}z<d/2\) equals
\(-\Gamma(z)^{-1}\int_1^\infty t^{z-1}|\Omega|q(t)\dd t\).
Consequently, on the strip
\((d-1)/2<\operatorname{Re}z<d/2\) one has
\begin{equation}\label{eq:strip}
 \zeta_\Omega(z)=\int_\Omega \frac1{\Gamma(z)}
   \int_0^\infty t^{z-1}
              \bigl(k_\Omega(t,x,x)-q(t)\bigr)\dd t\dd x.
\end{equation}
The two integrations can be interchanged by absolute convergence
since \(k_\Omega(t,x,x)-q(t)\le0\). At each fixed interior \(x\)
the inner heat integral also makes sense at \(z=1\). Indeed,
the free heat kernel integrated over \((0,\infty)\) is the Newtonian
kernel off the diagonal. The local Gaussian estimate used in
Theorem~\ref{thm:critical} permits taking the diagonal limit after
subtraction on \((0,1)\), while on \((1,\infty)\) the free term
is integrable because \(d>2\). Thus the inner integral at \(z=1\)
equals \(m(x)\).

On a collar \(0<r<r_0\), subtract the terms \(0\le j\le d-3\) in
\eqref{eq:profiles} for \(0<t<1\). The remaining boundary error is
bounded by \(C_L t^{-1}(1+r/\sqrt t)^{-L}\), plus a smooth
error flat at \(t=0\). For \(L>1\) its integral in \(r\) is
\(O(t^{-1/2})\), since the integral of
\((1+r/\sqrt t)^{-L}\) is \(O(\sqrt t)\).
Off the collar the Gaussian estimate gives rapid small-time decay.
For \(t\ge1\), the heat kernel decays exponentially and the free
term is \(q(t)\). The combined remainder therefore has a holomorphic
Mellin transform for \(1/2<\operatorname{Re}z<d/2\). At \(z=1\)
it is absolutely integrable in space and time. In particular its
spatial integral is the limit of its integrals over \(r(x)>\delta\)
by dominated convergence.

For each \(j\) and \(y\), denote by \(F_j(y,z)\) the truncated
profile term
\[
 \frac1{\Gamma(z)}
   \int_0^{r_0}\int_0^1 t^{z-1+(j-d)/2}
                   b_j(y,r/\sqrt t)\dd t\dd r.
\]
It converges for \(\operatorname{Re}z>(d-j-1)/2\).
The term \(L_j(y,z)\) with \(1<t<\infty\) in place of \(0<t<1\)
converges for \(\operatorname{Re}z<(d-j)/2\), which includes a
neighborhood of \(z=1\) for all \(j\le d-3\).
On the overlap of the two half-planes, \(F_j+L_j\) is the full
model integral. The substitution \(u=r/\sqrt t\) gives its Mellin
density in \(r\) and its integral in \(r\), respectively,
\[
 r^{2z+j-d}C_j(y,z),\qquad
 C_j(y,z)\frac{r_0^{\,2z+j-d+1}}{2z+j-d+1},
\]
where
\[
 C_j(y,z)=\frac{2}{\Gamma(z)}
      \int_0^\infty u^{d-j-2z-1}b_j(y,u)\dd u .
\]
Smoothness at \(u=0\) and rapid decay at infinity show that \(C_j\)
is holomorphic for \(\operatorname{Re}z<(d-j)/2\).
Subtracting \(L_j\) from the full expression continues \(F_j\)
to \(z=1\). This continuation is performed separately for each
profile on its own overlap strip. In the spatial integral of the
profile at \(z=1\), the same large-time term has limit \(L_j(y,1)\)
as \(\delta\downarrow0\). It therefore cancels in the comparison.

It remains to compare the full model finite parts. For \(j<d-3\)
write \(m_j=d-j-3>0\). The integral in \(r\) from \(\delta\) to
\(r_0\) at \(z=1\) equals
\[
 \frac{C_j(y,1)}{m_j}\bigl(\delta^{-m_j}-r_0^{-m_j}\bigr).
\]
Its constant term is the value of \(F_j+L_j\) at \(z=1\).
For \(j=d-3\) the spatial term is
\(C_j(y,1)(\log r_0-\log\delta)\).
These formulas give all the spatial subtractions. In the exceptional
case \(j=d-3\), the continued full profile has the Laurent expansion
\[
 \frac{C_j(y,z)r_0^{2(z-1)}}{2(z-1)}
 =\frac{C_j(y,1)}{2(z-1)}
   +C_j(y,1)\log r_0+\frac12\partial_z C_j(y,1)+O(|z-1|).
\]
Differentiation under the \(u\) integral and
\(-\psi(1)=\gamma\) give
\[
 \frac12\partial_z C_{d-3}(y,1)
 =\int_0^\infty b_{d-3}(y,u)(\gamma-2\log u)\dd u .
\]
Integration along the boundary now proves \eqref{eq:inverse}.
\end{proof}

To compare the ball values below with the determinant literature, put
\(\zeta_{P+q}(s)=\Tr((P+q)^{-s})\) for \(P=P_B\) and \(q\ge0\).
The identity \(\partial_q\zeta_{P+q}(s)=-s\zeta_{P+q}(s+1)\),
continued meromorphically in \(s\), gives
\[
 \left.\partial_q\zeta'_{P+q}(0)\right|_{q=0}
 =-\FP_{s=1}\zeta_B(s).
\]
Thus the coefficient of \(q=m^2\) in the expansion of
\(\zeta'_{P+m^2}(0)\) determines the finite part at \(s=1\).
The critical trace \(\T_d(B)\) in \eqref{eq:critical} uses \(s=d/2\).

\subsection{The correction in dimension three}

\begin{corollary}\label{cor:three}
In dimension three, writing \(S=|\partial\Omega|\), one has
\begin{equation}\label{eq:three}
 \FP_{z=1}\zeta_\Omega(z)
 =\lim_{\delta\downarrow0}
     \left[\int_{r(x)>\delta}m(x)\dd x-\frac{S}{8\pi}\log\delta\right]
   -\frac{S}{8\pi}(\gamma+\log2).
\end{equation}
There is also the eigenvalue-cutoff formula
\begin{align}
 \lim_{\Lambda\to\infty}\left[
   \sum_j\frac{(1-\lambda_j/\Lambda)_+^2}{\lambda_j}
   -\frac{4|\Omega|}{15\pi^2}\sqrt{\Lambda}
   +\frac{S}{16\pi}\log\Lambda\right]
 =\FP_{z=1}\zeta_\Omega(z)+\frac{3S}{32\pi}.
 \label{eq:riesz}
\end{align}
For the unit ball \(B\subset\R^3\), this gives
\(\FP_{z=1}\zeta_B(z)=1-\log2-\gamma/2\), as also follows from
Fucci and Kirsten \cite[Eq.~(6.1) in the arXiv version]{FucciKirsten}.
Since \(S=4\pi\), the limit in \eqref{eq:riesz} is
\(11/8-\log 2-\gamma/2\).
\end{corollary}

\begin{proof}
For \(d=3\) the only nonintegrable collar term is the profile
\(j=0\). Since \(C_0(y,1)=2\int_0^\infty b_0(y,u)\dd u=-1/(8\pi)\),
its radial integral gives the \(\log\delta\) term in
\eqref{eq:three}. For the correction, differentiation of
\(\int_0^\infty u^s e^{-u^2}\dd u=\tfrac12\Gamma((s+1)/2)\) at
\(s=0\) gives
\(\int_0^\infty e^{-u^2}\log u\dd u=\tfrac{\sqrt\pi}{4}\psi(1/2)\).
Substituting in \eqref{eq:inverse} and using
\(\psi(1/2)=-\gamma-2\log2\) proves \eqref{eq:three}.

For \eqref{eq:riesz}, denote its cutoff sum by \(S_2(\Lambda)\).
Each summand is continuously differentiable through
\(\Lambda=\lambda_j\) and its derivative is
\(2(\Lambda-\lambda_j)_+/\Lambda^3\). Hence
\(S_2'(\Lambda)=2\Lambda^{-3}R_1(\Lambda)\), where
\(R_1(\Lambda)=\sum_j(\Lambda-\lambda_j)_+\).
Frank and Geisinger \cite[Theorem~1.1]{FrankGeisinger} give, for some
\(\eta>0\),
\[
 R_1(\Lambda)=\frac{|\Omega|}{15\pi^2}\Lambda^{5/2}
       -\frac{S}{32\pi}\Lambda^2+O(\Lambda^{2-\eta}).
\]
Indeed, their expansion for
\(\operatorname{Tr}(-h^2\Delta_\Omega-1)_-=h^2R_1(h^{-2})\)
has coefficients \(L_3|\Omega|\) and \(-L_2 S/4\),
where
\(L_j=(2\pi)^{-j}\int_{\R^j}(1-|\xi|^2)_+\dd\xi
 =2\omega_j/[(j+2)(2\pi)^j]\).
Taking \(h=\Lambda^{-1/2}\) yields the displayed coefficients.
Integrating \(S_2'\) gives
\[
 S_2(\Lambda)=\frac{4|\Omega|}{15\pi^2}\sqrt{\Lambda}
       -\frac{S}{16\pi}\log\Lambda+C+O(\Lambda^{-\eta}).
\]
For \(\operatorname{Re}s>1/2\) we may integrate the sum term by
term in its Mellin transform. For a single eigenvalue the
substitution \(v=\lambda_j/\Lambda\) gives
\[
 \int_{\lambda_j}^\infty
      \frac{(1-\lambda_j/\Lambda)^2}{\lambda_j}
                   \Lambda^{-s-1}\dd\Lambda
   =\lambda_j^{-1-s}\int_0^1 (1-v)^2 v^{s-1}\dd v
   =\lambda_j^{-1-s}\mathrm B(s,3).
\]
The transform is therefore \(\mathrm B(s,3)\zeta_\Omega(1+s)\).
On the other hand, integrating the three terms of the asymptotic
expansion on \(1\le\Lambda<\infty\) continues the transform as
\[
 \frac{4|\Omega|}{15\pi^2(s-1/2)}
 -\frac{S}{16\pi s^2}+\frac{C}{s}
 +\text{a function holomorphic at }s=0.
\]
The remainder is holomorphic there by the power decay, and the
integral on \((0,1)\) is entire because the sum vanishes near zero.
Since \(\mathrm B(s,3)=2/[s(s+1)(s+2)]=1/s-3/2+O(s)\),
comparison of the double-pole coefficients gives
\(\operatorname{Res}_{s=0}\zeta_\Omega(1+s)=-S/(16\pi)\).
Comparing the simple-pole coefficients gives
\(C=\FP_{z=1}\zeta_\Omega(z)+3S/(32\pi)\), as claimed.

For the unit ball put \(\rho=|x|\). The Kelvin image gives
\(m(x)=-1/[4\pi(1-\rho^2)]\). The spatial integral over
\(\rho<1-\delta\) is
\(1-\delta-\tfrac12\log((2-\delta)/\delta)\).
The spatial finite part is \(1-\tfrac12\log2\). Inserting \(S=4\pi\)
in \eqref{eq:three} gives the stated value.
\end{proof}

\subsection{The correction in dimension four}

\begin{corollary}\label{cor:four}
For \(d=4\), let \(H\) be the sum of the principal curvatures with
respect to the outward unit normal, positive on the sphere. Then
\begin{align}
 \FP_{z=1}\zeta_\Omega(z)
 &=\FP_{\delta\downarrow0}\int_{r(x)>\delta}m(x)\dd x
   \notag\\
 &\quad+\frac{2\gamma/3+1/18}{(4\pi)^2}
                          \int_{\partial\Omega}H(y)\dd S(y).
 \label{eq:four}
\end{align}
For the unit ball \(B\subset\R^4\), this gives
\(\FP_{z=1}\zeta_B(z)=5/24+(\gamma-\log 2)/4\), as also follows
from Fucci and Kirsten \cite[Eq.~(6.2) in the arXiv version]{FucciKirsten}.
\end{corollary}

\begin{proof}
We compute the first correction to the reflected heat profile.
Use Euclidean coordinates centered at \(y\) with inward normal
\(x_d\) and principal coordinates \(x'\). Let \(h=\sqrt t\) and
\(K_h(s;X,Y)=h^d k_\Omega(h^2s,y+hX,y+hY)\). The rescaled
boundary is \(X_d=h q_1(X')+O(h^2|X'|^3)\), where
\(q_1(X')=\tfrac12\sum_i\kappa_i(y)X_i^2\). Fix \(Y=(0,u)\),
\(u>0\). In fixed interior coordinates the first coefficient
\(Q(s;X,Y)\) of \(K_h\) after the half-space term \(k_+(s;X,Y)\)
solves the homogeneous heat equation. The initial distribution
is independent of \(h\), so \(Q\) has zero initial data. This
also follows from the localized heat expansion, in which the
boundary correction vanishes rapidly as \(s\downarrow0\) with
the pole at a fixed positive normal distance from the boundary
\cite[Def.~3.3, Eqs.~(36)--(37), and Thm.~3.12]{Grieser}.

To expand the boundary condition, pull the rescaled kernel back
to \(X_d\ge0\) by adding the boundary graph to \(X_d\).
The first coefficient in the pulled-back kernel is
\(Q+q_1\partial_{X_d}k_+\), which vanishes on \(X_d=0\). Thus the
boundary value of \(Q\) is \(-q_1\partial_{X_d}k_+\).
The half-space heat Poisson formula, the local form of the
Hadamard variation \cite{Ozawa}, gives
\[
 Q(1;Y,Y)=-\int_0^1\int_{\R^{d-1}}
               q_1(v)D_s(v,u)D_{1-s}(v,u)\dd v\dd s,
\]
where \(D_s\) is the inward normal derivative of the image kernel,
\[
 D_s(v,u)=\frac{u}{s}(4\pi s)^{-d/2}
       \exp\!\left[-\frac{|v|^2+u^2}{4s}\right].
\]
The Poisson integral is valid for the quadratic data since the
normal derivatives have Gaussian decay. Uniqueness of the
zero-initial Dirichlet problem in the polynomial-growth class
identifies it with the correction in the rescaled expansion.
Equivalently one can
first cut off \(q_1\) in \(v\) and then let the cutoff radius
tend to infinity by absolute convergence. Set \(A_s=s(1-s)\).
The Gaussian in \(v\) in the product has variance \(2A_s\) in each
coordinate. Its integral against \(q_1\) is therefore
\[
 \int_{\R^{d-1}}q_1(v)e^{-|v|^2/(4A_s)}\dd v
   =H(y)A_s(4\pi A_s)^{(d-1)/2}.
\]
It follows that \(Q(1;Y,Y)=-H(y)(4\pi)^{-(d+1)/2}u^2 I(u)\), where
\[
 I(u)=\int_0^1 A_s^{-1/2}e^{-u^2/(4A_s)}\dd s
     =2\int_0^{\pi/2}e^{-u^2\sec^2\theta}\dd\theta.
\]
The last identity uses \(2s-1=\sin\theta\). Differentiating for
\(u>0\) and setting \(v=\tan\theta\) yields
\(I'(u)=-4u e^{-u^2}\int_0^\infty e^{-u^2v^2}\dd v
=-2\sqrt\pi\,e^{-u^2}\).
Together with \(I(0)=\pi\) this gives
\(I(u)=\pi\operatorname{erfc}(u)\).
Multiplying the free-subtracted expansion by the collar Jacobian
\(J_\partial(y,r)=1-rH(y)+O(r^2)\) gives
\[
 b_1(y,u)=(4\pi)^{-d/2}H(y)
 \left[u e^{-u^2}-\frac{\sqrt\pi}{2}u^2\operatorname{erfc}(u)\right].
\]
The two terms also follow from Avramidi's normal Jacobian and first
reflected Dirichlet coefficient \cite[Eqs.~(35)--(38)]{Avramidi}.
To evaluate the logarithmic moment, first compute the moments
with weight \(u^\alpha\) for \(\alpha\) close to \(0\). The two
terms in brackets give
\[
 \frac12\Gamma(1+\alpha/2)
   -\frac{\Gamma(2+\alpha/2)}{2(3+\alpha)}.
\]
For the second term, integrate first with respect to \(u\) in
the defining Gaussian integral for \(\operatorname{erfc}\).
The displayed expression has value \(1/3\) and derivative
\(-\gamma/6-1/36\) at \(\alpha=0\). Hence its moment with weight
\(\gamma-2\log u\) is \(2\gamma/3+1/18\).
Inserting this in \eqref{eq:inverse} proves \eqref{eq:four}.

For the unit ball, the Kelvin image gives
\(m(x)=-1/[4\pi^2(1-|x|^2)^2]\). With
\(a_\delta=\delta(2-\delta)\), radial integration gives
\[
 \int_{|x|<1-\delta}m(x)\dd x
 =\frac14-\frac{1}{4a_\delta}-\frac14\log a_\delta
 =-\frac1{8\delta}-\frac14\log\delta
    +\frac3{16}-\frac14\log2+O(\delta).
\]
Since \(H=3\) and \(|\partial B|=2\pi^2\), the curvature correction
is \(\gamma/4+1/48\), giving the stated finite part.
\end{proof}
\medskip
\noindent\textbf{Conflict of interest.}
The author declares that there are no conflicts of interest
related to this work.

\medskip
\noindent\textbf{Declaration on the use of generative AI.}
During the preparation of this manuscript, OpenAI's ChatGPT was used
through Codex to explore mathematical arguments, draft and revise
portions of the proofs and exposition, and edit the LaTeX source.
The authors take full responsibility for the mathematical claims,
proofs, and final text of the manuscript.


\begin{thebibliography}{99}

\bibitem{Amore}
P. Amore, \emph{Exact sum rules for quantum billiards of arbitrary shape},
Ann. Physics \textbf{388} (2018), 12--25.

\bibitem{Avramidi}
I. G. Avramidi, \emph{A method for calculating the heat kernel for
manifolds with boundary}, Phys. Atomic Nuclei \textbf{56} (1993),
138--142. See also arXiv:hep-th/9509078.

\bibitem{Baernstein}
A. Baernstein II, with D. Drasin and R. S. Laugesen,
\emph{Symmetrization in Analysis}, Cambridge University Press,
Cambridge, 2019.

\bibitem{BEK}
M. Bordag, E. Elizalde and K. Kirsten, \emph{Heat kernel coefficients
of the Laplace operator on the \(D\)-dimensional ball},
J. Math. Phys. \textbf{37} (1996), 895--916.

\bibitem{BGKE}
M. Bordag, B. Geyer, K. Kirsten and E. Elizalde,
\emph{Zeta function determinant of the Laplace operator on the
\(D\)-dimensional ball}, Comm. Math. Phys. \textbf{179} (1996), 215--234.

\bibitem{BrascoDePhilippisVelichkov}
L. Brasco, G. De Philippis and B. Velichkov,
\emph{Faber--Krahn inequalities in sharp quantitative form},
Duke Math. J. \textbf{164} (2015), 1777--1831.

\bibitem{BrascoFranzina}
L. Brasco and G. Franzina, \emph{On the Hong-Krahn-Szego inequality
for the \(p\)-Laplace operator}, Manuscripta Math. \textbf{141}
(2013), 537--557.

\bibitem{BLNP}
D. Bucur, J. Lamboley, M. Nahon and R. Prunier,
\emph{Sharp quantitative stability of the Dirichlet spectrum near the ball},
Comm. Pure Appl. Math. \textbf{79} (2026), 827--896.
See also arXiv:2304.10916.

\bibitem{ChaudhuriFerrari}
S. Chaudhuri and F. Ferrari, \emph{Dirichlet scalar determinants on
two-dimensional constant curvature disks}, Ann. Henri Poincar\'e
\textbf{27} (2026), 2003--2039.

\bibitem{Dostanic}
M. R. Dostani\'c, \emph{Regularized trace of the inverse of the Dirichlet
Laplacian}, Comm. Pure Appl. Math. \textbf{64} (2011), no.~8,
1148--1164. \url{https://doi.org/10.1002/cpa.20368}.

\bibitem{Duren}
P. L. Duren, \emph{Univalent Functions},
Grundlehren der mathematischen Wissenschaften, vol.~259,
Springer, New York, 1983.

\bibitem{FrankGeisinger}
R. L. Frank and L. Geisinger,
\emph{Two-term spectral asymptotics for the Dirichlet Laplacian on a
bounded domain}, in \emph{Mathematical Results in Quantum Physics},
World Scientific, 2011, 138--147. See also arXiv:1105.5182.

\bibitem{FucciKirsten}
G. Fucci and K. Kirsten, \emph{Small mass expansion of functional
determinants on the generalized cone}, J. Phys. A: Math. Theor.
\textbf{43} (2010), 365204. See also arXiv:0912.3840.

\bibitem{Geisinger}
L. Geisinger, \emph{A short proof of Weyl's law for fractional
differential operators}, J. Math. Phys. \textbf{55} (2014), 011504.

\bibitem{GeisingerWeidl}
L. Geisinger and T. Weidl, \emph{Universal bounds for traces of the
Dirichlet Laplace operator}, J. Lond. Math. Soc. (2) \textbf{82}
(2010), no.~2, 395--419. See also \url{https://arxiv.org/abs/0909.1266v2}.

\bibitem{GKMR}
J. G\'omez, D. Kalaj, P. Melentijevi\'c and J. P. G. Ramos,
\emph{Uniform stability of concentration inequalities and applications},
Proc. Lond. Math. Soc. (3) \textbf{131} (2025), no.~6, e70114.

\bibitem{Grieser}
D. Grieser, \emph{Notes on heat kernel asymptotics}, lecture notes,
13 August 2004. \url{https://web.math.ku.dk/~grubb/notes/heat.pdf}.

\bibitem{Grubb}
G. Grubb, \emph{The local and global parts of the basic zeta
coefficient for operators on manifolds with boundary},
Math. Ann. \textbf{341} (2008), 735--788.

\bibitem{ItzyksonMoussaLuck}
C. Itzykson, P. Moussa and J.-M. Luck, \emph{Sum rules for quantum billiards},
J. Phys. A \textbf{19} (1986), L111--L115.

\bibitem{LapidusVF}
M. L. Lapidus and M. van Frankenhuijsen, \emph{Fractal Geometry,
Complex Dimensions and Zeta Functions: Geometry and Spectra of Fractal
Strings}, 2nd ed., Springer, New York, 2013.

\bibitem{Ludewig}
M. Ludewig, \emph{Asymptotic expansions and conformal covariance of
the mass of conformal differential operators},
Ann. Global Anal. Geom. \textbf{52} (2017), 237--268.

\bibitem{Luttinger}
J. M. Luttinger, \emph{Generalized isoperimetric inequalities},
J. Math. Phys. \textbf{14} (1973), no.~5, 586--593.
\url{https://doi.org/10.1063/1.1666363}.

\bibitem{Melentijevic}
P. Melentijevi\'c, \emph{Sharp stability of convex functionals on
weighted Bergman spaces with applications},
arXiv:2508.01939v4 (2025).

\bibitem{Ozawa}
S. Ozawa, \emph{Hadamard's variation of the Green kernels of heat
equations and their traces I}, J. Math. Soc. Japan \textbf{34}
(1982), 455--473.

\end{thebibliography}
\end{document}